\documentclass[12pt]{article}
\usepackage{amsmath,amsthm, algorithm, amsfonts,latexsym,amsopn,verbatim,amscd,amssymb,enumerate,amssymb,cite}
\usepackage{graphicx}
\usepackage[a4paper,portrait,margin=1 in]{geometry}
\usepackage{subcaption}
\usepackage{mathrsfs}
\usepackage{float}
\usepackage{authblk}
\usepackage{epstopdf}
\theoremstyle{plain}
\usepackage{wasysym}

\newtheorem{lemma}{Lemma}[section]
\theoremstyle{definition}

\numberwithin{equation}{section}
\usepackage[bookmarksnumbered, colorlinks, plainpages]{hyperref}
\usepackage{ctable}
\usepackage{mathtools}
\usepackage{caption}
\usepackage{makecell}
\usepackage{enumitem}
\usepackage{xcolor}
\newtheorem{theorem}{Theorem}
\setcellgapes{4pt}
\begin{document}
	\begin{center}
		\Large{\textbf{APPROXIMATION OF SOLUTION TO HYBRID EULER-BERNOULLI BEAM TYPE EQUATION WITH DEVIATED ARGUMENT}}
	\end{center}
 \begin{center}
   \begin{center}
		\textbf{  Rajib Haloi$^1$, Monuj Gogoi$^{2*}$}\\
	    
         \textit{$^{1,2*}$Department of Applied Sciences, Tezpur University, Sonitpur, Assam, Pin 784028, India}\\
                   \end{center}
  \begin{center}
    \textit{Email:  rajib.haloi@gmail.com,  mgogoi096@gmail.com}\\
    \textit{Corresponding Author: Monuj Gogoi }\\
      \textit{$^{*}$author of correspondence: mgogoi096@gmail.com }
      \end{center}
  \end{center}
  \textbf{Abstract:} 
This work investigates a class of hybrid Euler-Bernoulli beam-type equation with deviated argument under suitable initial and boundary conditions. The analysis is carried out within the framework of operator semigroups in Banach algebra, combined with a Rothe-type time discretization scheme and Gronwall-type inequalities to construct successive approximations. The existence and uniqueness of a strong solution are established, together with relevant a priori estimates. Finally, a numerical example is considered to illustrate the applicability of the theoretical results, and a numerical solution surface is displayed to demonstrate the qualitative behavior of the solution.
\vspace*{.2cm} 
\vspace*{.2cm}  
\section{Introduction}
Quadratic perturbations of nonlinear differential equations have attracted considerable attention in recent years and are commonly referred to as hybrid differential equations. These equations arise in many nonlinear models where the interaction between linear and nonlinear components plays an essential role. In 2010, Dhage and Lakshmikantham \cite{Dhage} established an existence theorem for hybrid nonlinear differential equations under mixed Lipschitz and Carath\'eodory conditions. In addition, several fundamental differential inequalities were derived, which were subsequently used to prove the existence of extremal solutions and a comparison result. The existence theory for such hybrid equations has been developed using hybrid fixed point theory. Further related developments can be found in \cite{Kumar, Shah} and the references cited therein.

Differential equations with deviating arguments are the generalization of differential equations in which the unknown function and its derivative are evaluated at different values of the argument. This characteristic allows such equations to model systems where the present state depends on past or future states, thereby introducing delay or advance effects (see, for instance, \cite{D., Haloi1, Ezhilarasi}).

Haloi \cite{Haloi2} studied the approximate controllability for the system consisting of nonautonomuos nonlocal finite delay differential
equation with deviating arguments in $X$,
\begin{equation*}
\begin{aligned}
\left[\dfrac{d}{dt} + A(t)\right] x(t)
&= f\!\left(t, x(t), x\!\left([h(x(t),t)]\right)\right) + Bu(t), \ \
 t \in J = [0,b], \\
x(t) &= \phi(t) + g(x)(t),
\ t \in [-a,0].
\end{aligned}
\end{equation*}
Here, the author \cite{Haloi2} assumed that for each $t \ge 0$, the operator $-A(t)$ generates a compact
analytic semigroup of bounded linear operators on $X$. The function $u(\cdot)$ represents a control function belonging to $L^{2}(J,U)$, where $U$ is a Hilbert space.
Moreover, $B$ denotes a bounded linear operator mapping $U$ into $X$. The mappings
$f : J \times X \times X \to X, \quad
h : X \times J \to J, \quad
g : C([-a,b],X) \to C([-a,0],X)$ satisfy suitable conditions in their arguments.\\
\indent
 Rothe's method \cite{Rothe} was first introduced by Rothe in 1930 for the study of parabolic differential equations. The idea of the method is to discretize the time domain using a suitable scheme, where the problem is evaluated at successive and uniformly spaced time levels. At each time step, the original time-dependent problem is transformed into a sequence of simpler problems. The approximate solution over the entire time interval is then obtained by applying linear interpolation between these discrete time levels. The resulting approximations are commonly referred to as Rothe's functions. This method simplifies time-dependent problems by converting them into a sequence  to solve problems and the final solution is obtained by analysing the limit of these approximations. (See \cite{Bekakra, Khatoon} and references cited therein).

On the other hand, the Euler–Bernoulli beam equation is a fundamental fourth-order partial differential equation used to describe the bending behaviour of elastic beams. Various aspects of these equations, including existence, uniqueness, periodic solutions, and numerical approximations, have been investigated by several authors. For instance, Chen et al.\ \cite{Chen} studied periodic solutions of nonlinear Euler--Bernoulli beam equations, while Baglan \cite{Baglan} established existence and uniqueness results under periodic boundary and integral over determination conditions. For more details, see \cite{Kundu}.

Along with theoretical studies, numerical methods for the analysis of the Euler–Bernoulli beam equation have also received considerable attention. Yu et al. \cite{Yu} presents a new numerical method to solve the constitutive equations of fractional-order viscoelastic Euler–Bernoulli beams based on Quasi-Legendre polynomials in the time domain. Bassuony et al.\cite{Bassuony} applied a Legendre-Laguerre-Galerkin algorithm to the uniform Euler-Bernoulli beams. In 2021, Maqbul et al. \cite{Gupta} established the existence and uniqueness of a strong solution, as well as approximate solutions, for an Euler–Bernoulli beam equation using Rothe’s method. 

Despite these developments, the study of hybrid Euler--Bernoulli beam equations involving deviated arguments remains relatively unexplored. In particular, the existence and uniqueness of strong solutions for such problems using constructive approximation methods have not been sufficiently addressed in the literature. Motivated by this gap, the present paper investigates a hybrid Euler--Bernoulli beam-type equation with deviated argument subject to suitable initial and boundary conditions.

The analysis is carried out using the semigroup theory of bounded linear operators together with Rothe’s time--discretization method. Approximate solutions are constructed through Rothe’s sequence, and the convergence analysis is established with the aid of Gronwall’s inequality. As a result, we prove the existence and uniqueness of a strong solution and derive corresponding a priori error estimates. Finally, an illustrative example is provided to demonstrate the applicability of the theoretical results.
\vspace{0.3cm}
\\
Motivated by the above literature, we consider the following hybrid Euler-Bernoulli beam type equation with deviated argument:
\begin{equation}
\frac{\partial^{2}}{\partial t^{2}}
\left(\frac{z(t,x)}{f(t,x)}\right)
+ 
\frac{\partial^{4}}{\partial x^{4}}
\left(\frac{z(t,x)}{f(t,x)}\right)
=
2\frac{\partial^{3}}{\partial t\,\partial x^{2}}
\left(\frac{z(t,x)}{f(t,x)}\right)
+ g\!\left(t, z(t,x), z(h(t,z(t,x)\right))),
\tag{1.1}
\label{1.1}
\end{equation}
$ \text{for all }\ t\in(0, T],\; x\in(0,1)$ together with the following initial conditions
\begin{equation}
{z(0,x)} = Z_{0}(x), \quad
\frac{\partial z}{\partial t}
(0,x) = Z_{1}(x), \quad
\frac{\partial^{2}z}{\partial x^{2}}(0,x) = Z_{2}(x),
\quad \forall x\in(0,1),
\tag{1.2}
\label{1.2}
\end{equation}
and the corresponding boundary conditions
\begin{equation*}
{z(t,0)} = z(t,1), \quad
\frac{\partial z}{\partial t}
(t,0)
= \frac{\partial z}{\partial t}
(t,1),
\end{equation*}
and
\begin{equation}
\frac{\partial^{2} z}{\partial x^{2}}(t,0)=
\frac{\partial^{2}z}{\partial x^{2}}(t,1),
\quad \forall t\in[0,T].
\tag{1.3}
\label{1.3}
\end{equation}

Here $T$ is a positive real number,
$f : [0,T]\times(0,1)\rightarrow \mathbb{R}\setminus \{0\}$ is a given nonzero function, and $Z_{0}$, $Z_{1}$, $Z_{2}$ and $g$ are suitable given functions.
We assume that $f(t,x)$ is continuously differentiable with respect to $t$
and twice continuously differentiable with respect to $x$, and satisfies
\[
|f(t,x)| \ge c > 0 \quad \text{for all } (t,x)\in[0, T]\times(0,1),
\]
so that the transformation $z \mapsto z/f$ is well defined. We establish approximate solutions and prove the existence and uniqueness of a strong solution to problems \eqref{1.1}-\eqref{1.3}.

In this article, we use the Rothes method to establish the existence and uniqueness of solution for the Hybrid Euler-Bernoulli beam type equation with deviated argument. The article is organised as follows. The abstract formulation and necessary preliminaries are presented in Sect. \ref{2}. In Sect. \ref{3}, we discuss the discretization scheme along with the corresponding a priori estimates. Sect. \ref{4} is devoted to the convergence analysis and the derivation of error estimates. The main theoretical results are established in Sect. \ref{5}. Finally, in Sect. \ref{6}, we illustrate the applicability of the obtained results through an example and a numerical solution surface is displayed to demonstrate the behavior of the solution.

\section{Abstract Formulation and Preliminaries}\label{2}

Let
\[
u(t,x) = \frac{z(t,x)}{f(t,x)},\quad \forall t\in [0,T].
\]
Define the auxiliary function $p(t,x)$ by
\begin{equation}
p(t,x)
=
\frac{\partial}{\partial t}
\left(\frac{z(t,x)}{f(t,x)}\right)
-
\frac{\partial^{2}}{\partial x^{2}}
\left(\frac{z(t,x)}{f(t,x)}\right).
\tag{2.1}
\label{2.1}
\end{equation}
Then, the problem \eqref{1.1}-\eqref{1.3} can be written as
\begin{equation}
\frac{\partial p(t,x)}{\partial t}
-
\frac{\partial^{2} p(t,x)}{\partial x^{2}}
=
g\!\left(t,z(t,x), z(h(t,z(t,x))) \right),
\quad t\in(0,T],\; x\in(0,1),
\tag{2.2}
\end{equation}
with the initial conditions
\begin{equation}
u(0,x)=\frac{z(0,x)}{f(0,x)} = U_{0}(x), \quad
p(0,x) = P_{0}(x),
\tag{2.3}
\end{equation}
and the boundary conditions
\begin{equation}
u(t,0)=\frac{z(t,0)}{f(t,0)} = \frac{z(t,1)}{f(t,1)}=u(t,1), \quad
p(t,0) = p(t,1),
\quad t\in[0,T],
\tag{2.4}
\end{equation}
where
\[
P_{0}(x) = u_{t}(0,x) - u_{xx}(0,x).
\]
Let $B$ be a Banach algebra. The domain and range of an operator are represented by $D(\cdot)$ and $R(\cdot)$, respectively. Let $z : [0,T] \to B$ and $p : [0,T] \to B$ represents the unknown functions, and let 
$g : [0,T] \times B \times B \to B,\ h : [0,T] \times B \to [0,T]$.
Define
\[
u(t)(x) := \frac{z(t,x)}{f(t,x)}, \quad 
p(t)(x) := p(t,x),
\]
and the nonlinear mapping
\begin{equation*}
\begin{aligned}
g(t,f(t)u(t),f(h(t,f(t)u(t)))u(h(t,u(t))))(x) = & g(t,f(t,x)u(t,x),f(h(t,f(t,x)u(t,x))) \\
& u(h(t,u(t,x))))).
\end{aligned}
\end{equation*}
We consider two linear operators $\mathscr{A}$ and $\mathscr {B}$ 
 given by:
\[
D(\mathscr A) = \left\{ u\in B : u''\in B,\; u(0)=u(1) \right\}, \quad \mathscr Au = -u'',
\]
and
\[
D(\mathscr B) = \left\{ p \in B : p''\in B,\; p(0)=p(1) \right\}, \quad \mathscr Bp = -p''.
\]
The operators $-\mathscr A$ and $-\mathscr B$ are infinitesimal generators of $C_0$  semigroup of contractions in $B$. 

Now consider the following assumptions:
\begin{itemize}
\item[(H1)] $T$ be a positive real number.

\item[(H2)] $U_0, P_0 \in B$.

\item[(H3)] The function $g : [0,T] \times B \times B \to B$ fulfills the Lipschitz condition; that is, there exists a constant $L_g \in (0,1]$ such that
\[
\|g(t,u_1,v_1) - g(s,u_2,v_2)\| \le L_g \big( |t-s| + \|u_1-u_2\|+\|v_1-v_2\| \big),
\]
for all $t,s \in [0,T]$ and for all $u_1,u_2,v_1,v_2 \in B$.
\item[(H4)] $f(t)$ is bounded on $[0,T] $ and $||f|| \leq k$, where $k$ is a constant. Moreover, there exists a constant $\mathscr K>0$ such that 
\begin{equation*}
    \inf _{t \in [0, T]} |f(t)| \geq \mathscr{K}>0.
\end{equation*}
\end{itemize}
Now, the system \eqref{1.1}-\eqref{1.3} can be expressed in the abstract form
\begin{align}
\frac{du(t)}{dt} + \mathscr Au(t) &= p(t), \tag{2.5}
\label{2.5}\\
\frac{dp(t)}{dt} + \mathscr Bp(t) &= g(t,f(t)u(t),f(h(t,f(t)u(t))))u(h(t,f(t)u(t)))), \tag{2.6}
\label{2.6}
\end{align}
with
\begin{equation}
u(0) = U_{0}, \quad p(0) = P_{0}.
\tag{2.7}
\label{2.7}
\end{equation}
Thus, solving the modified hybrid Euler-Bernoulli beam with deviated argument problem \eqref{1.1}-\eqref{1.3} is equivalent to solving the abstract system \eqref{2.5}-\eqref{2.7}.

\begin{lemma}\label{lem2.1} \cite{Pazy}
Let $I$ denote the identity operator on $B$. Suppose that $-\mathscr A$ is the infinitesimal generator of a $C_{0}$-semigroup of contractions on $B$, then
\[
\langle \mathscr Ab, b \rangle \ge 0 \quad \text{if } b \in D(\mathscr A),
\]
and
\[
R(I + \delta \mathscr A) = B \quad \text{if}\  \delta > 0,
\]
where $R(\cdot)$ denotes the range of the operator.
\end{lemma}

\begin{lemma}\label{lem2.2} \cite{kato}
Let $-A$ be the infinitesimal generator of a $C_{0}$-semigroup of contractions on $B$.  If $\{b_m\}_{m \in \mathbb{N}} \subset D(A)$ such that
\[
b_m \to b \quad \text{in } B
\]
and
\[
\{Ab_m\} \text{ is bounded in } B,
\]
then $b \in D(A)$ and
\[
Ab_m \rightharpoonup Ab \quad \text{in } B,
\]
where $\rightharpoonup$ denotes weak convergence in $B$.
\end{lemma}
\section{Discretization and A Priori Estimates}\label{3}
We divide the interval \( [0,T] \) into \( m \) equal subintervals 
\( [t_{j-1}^m, t_j^m] \), each of length \( h_m = \frac{T}{m} \), 
where \( m \in \mathbb{N} \). The partition points are given by 
\( t_0^m = 0 \) and \( t_j^m = j h_m \) for \( j = 1,2,\ldots,m \). 
We also define the initial values by \( u_0^m = U_0 \) and 
\( p_0^m = P_0 \) for all \( m \in \mathbb{N} \).

We introduce the sequences $\{u_j^m\}$ and $\{p_j^m\}$, defined recursively as the unique solutions to the equations below,
\begin{equation}
\frac{u^{m}_{j} - u^{m}_{j-1}}{h_m}
+ \mathscr A u^{m}_{j}
= p^{m}_{j-1},
\tag{3.1}
\label{3.1}
\end{equation}
and
\begin{equation}
\frac{p^{m}_{j} - p^{m}_{j-1}}{h_m}
+  \mathscr B p^{m}_{j}
= g\!\left(t^{m}_{j}, F^{m}_{j-1}\right),
\tag{3.2}
\label{3.2}
\end{equation}
for $j = 1,2,\ldots,m$, where
\[
F^{m}_{j-1}
= \Big(
f(t^{m}_{j})u^{m}_{j-1},
\, f\!\big(h(t^{m}_{j}, f(t^{m}_{j})u^{m}_{j-1}))
u\!\big(h(t^{m}_{j}, f(t^{m}_{j})u^{m}_{j-1})))
\]
The existence and uniqueness of the pair $\{u_j^m\}$ and $\{p_j^m\}$ follow (\ref{3.1})-(\ref{3.2}) from the lemma \eqref{lem2.1}.
\begin{lemma}
There exists a constant $C > 0$ such that
\[
\|u_j^m - U_0\| + \|p_j^m - P_0\| \leq C,
\]
for every $j = 1,2,\ldots,m$ and all $m \in \mathbb{N}$.
\end{lemma}
\begin{proof}
Using \eqref{3.1}, we obtain
\begin{equation}
\frac{u_j^m - u_0^m}{h_m} + \mathscr A(u_j^m - u_0^m)
= \frac{u_{j-1}^m - u_0^m}{h_m} + p_{j-1}^m - \mathscr Au_0^m.
\tag{3.3}
\end{equation}
Then,
\begin{align*}
\left\langle \frac{u_j^m - u_0^m}{h_m},\, u_j^m - u_0^m \right\rangle
&+  \left\langle \mathscr A(u_j^m - u_0^m),\, u_j^m - u_0^m \right\rangle \\
&= \left\langle \frac{u_{j-1}^m - u_0^m}{h_m},\, u_j^m - u_0^m \right\rangle
+ \left\langle p_{j-1}^m,\, u_j^m - u_0^m \right\rangle \\
&\quad -  \left\langle \mathscr Au_0^m,\, u_j^m - u_0^m \right\rangle .
\end{align*}
Using Lemma \ref{2.1}, we obtain
\begin{equation}
\frac{1}{h_m} \|u_j^m - u_0^m\|
\le \frac{1}{h_m} \|u_{j-1}^m - u_0^m\|
+ \|p_{j-1}^m\| + \|\mathscr Au_0^m\|.
\tag{3.4}
\end{equation}
Therefore, 
\begin{equation}
 \|u_j^m - u_0^m\|
\le  \|u_{j-1}^m - u_0^m\|
+ h_m\|p_{j-1}^m\| + h_m\|\mathscr Au_0^m\|.
\tag{3.5}
\end{equation}
Thus,
\begin{align*}
\|u_j^m - u_0^m\|
&\le h_m \sum_{i=1}^{j} \|p_{i-1}^m\| +  j h_m \|\mathscr Au_0^m\| \\
&\le h_m \sum_{i=1}^{j} \|p_{i-1}^m - p_0^m\|
+ j h_m \|p_0^m\| +  j h_m \|\mathscr Au_0^m\| \\
&\le h_m \sum_{i=1}^{j} \|p_i^m - p_0^m\|
+ T \|P_0\| + T \|\mathscr AU_0\|.
\tag{3.6}
\end{align*}
By \eqref{3.2}, we obtain
\begin{equation}
\frac{p_j^m - p_0^m}{h_m} + \mathscr B(p_j^m - p_0^m)
= \frac{p_{j-1}^m - p_0^m}{h_m}
+ g(t_j^m, F_{j-1}^m) - \mathscr Bp_0^m.
\tag{3.7}
\end{equation}
Then,
\begin{align*}
\left\langle \frac{p_j^m - p_0^m}{h_m},\, p_j^m - p_0^m \right\rangle
&+  \left\langle \mathscr B(p_j^m - p_0^m),\, p_j^m - p_0^m \right\rangle \\
&= \left\langle \frac{p_{j-1}^m - p_0^m}{h_m},\, p_j^m - p_0^m \right\rangle
+ \left\langle g(t_j^m, F_{j-1}^m),\, p_j^m - p_0^m \right\rangle \\
&\quad -  \left\langle \mathscr Bp_0^m,\, p_j^m - p_0^m \right\rangle.
\end{align*}
Using lemma \eqref{2.1}, we obtain
\begin{equation}
\frac{1}{h_m}\|p_j^m - p_0^m\|
\le \frac{1}{h_m}\|p_{j-1}^m - p_0^m\|
+ \|g(t_j^m, F_{j-1}^m)\|
+ \|\mathscr Bp_0^m\|.
\tag{3.8}
\end{equation}
Therefore,
\begin{equation}
\|p_j^m - p_0^m\|
\le \|p_{j-1}^m - p_0^m\|
+ h_m\|g(t_j^m, F_{j-1}^m)\|
+  h_m \|\mathscr Bp_0^m\|.
\tag{3.9}
\end{equation}
Thus,
\begin{equation*}
\|p_j^m - p_0^m\|
\le h_m \sum_{i=1}^{j} \|g(t_i^m, F_{i-1}^m)\| +  j h_m \|\mathscr B p_0^m\|
\end{equation*}
where
\begin{equation*}
\begin{aligned}
    \|g(t^m_i,\ F^m_{i-1})\| & \leq L_g (|t^m_i|+ k\|u^m_{i-1}-u^m_0\|+k\|u(h(t^m_i,\ f(t^m_i)u^m_{i-1}))-u^m_0\|)\\
    & \leq L_g (|t^m_i|+ k\|u^m_{i-1}-u^m_0\| +k(L_u(|t_i^m|+k\|u^m_{i-1}-u^m_0\|)\\
    & \leq L_g ((1+kL_u)|t^m_i|+k(1+kL_u)\|u^m_{i-1}-u^m_0\|).
\end{aligned}
\end{equation*}
So
\[ \|p^m_j-p^m_0\|
\le h_m \sum_{i=1}^{j}
\Big(L_g(1+kL_u)|t^m_j|+k(1+kL_u)\|u^m_{i-1}-u^m_0\|)+\|g(0,F^m_0)\|\bigg) + jh_m\|\mathscr Bp^m_0\|.
\tag{3.10}
\]
Now, \[\sum_{i=1}^j\ t_i^m=\sum_{i=1}^j\ (ih_m) = h_m \frac{i(i+1)}{2}\leq \frac{T^2}{2}. \]
Thus,
\begin{equation}
L_g(1+kL_u)h_m\sum_{i=1}^j\ t^m_i \leq \frac{L_g}{2}(1+kL_u)T^2.
\tag{3.11}
\end{equation}
where
\[
\alpha_1
= \frac{L_g}{2}(1+kL_u)T^2+T\|\mathscr Bz^m_0\|+T\|g(0,F^m_0)\| \ \text{and} \ \beta_1 = L_g k(1+kL_u).
\]
Then, \[\|p_j^m-p^m_0\| \leq \alpha_1 +\beta_1 h_m \sum_{i=1}^j \|u_{i-1}^m-u_0^m\|.\]
Applying Gronwall’s inequality, we obtain
\[
\|p_j^m - p_0^m\|
\le {\alpha_1}
\exp ( \beta_1 t^m_j) \le {\alpha_1}
\exp ( \beta_1 T).
\]
Similarly,
\[
\|u_j^m-u_0^m\| \le \frac{\alpha_2}{1 - h_m}
\exp\!\left( \frac{(j-1)h_m}{1 - h_m} \right).
\]
Hence, \[
\|u_j^m - U_0\| + \|p_j^m - P_0\| \leq C.
\]
Therefore, it is bounded.
\end{proof}

\begin{lemma}\label{lemma 3.2}
There exists a constant $C > 0$ such that
\begin{equation}
\|u_j^m - u_{j-1}^m\| + \|p_j^m - p_{j-1}^m\| \leq h_m C,
\tag{3.12}
\end{equation}
for every $j = 1,2,\ldots,m$ and all $m \in \mathbb{N}$.
\end{lemma}

\begin{proof}
Using \eqref{3.1}, we obtain
\begin{equation}
\frac{u_j^m - u_{j-1}^m}{h_m} + \mathscr A(u_j^m - u_{j-1}^m)
= \frac{u_{j-1}^m - u_{j-2}^m}{h_m} + p_{j-1}^m - p_{j-2}^m.
\tag{3.13}
\end{equation}
Then,
\begin{align*}
\left\langle \frac{u_j^m - u_{j-1}^m}{h_m},\, u_j^m - u_{j-1}^m \right\rangle
&+  \left\langle \mathscr A(u_j^m - u_{j-1}^m),\, u_j^m - u_{j-1}^m \right\rangle \\
&= \left\langle \frac{u_{j-1}^m - u_{j-2}^m}{h_m},\, u_j^m - u_{j-1}^m \right\rangle
+ \left\langle p_{j-1}^m - p_{j-2}^m,\, u_j^m - u_{j-1}^m \right\rangle. \\
\end{align*}
Taking the inner product with $u_j^m - u_{j-1}^m$ and using Lemma \ref{2.1}, we obtain
\begin{equation}
\frac{1}{h_m}\|u_j^m - u_{j-1}^m\| \le \frac{1}{h_m}\|u_{j-1}^m - u_{j-2}^m\| + \|p_{j-1}^m - p_{j-2}^m\|.
\tag{3.14}
\end{equation}
Thus, for $j=2,3,\ldots,m$, we have
\begin{equation}
\frac{1}{h_m}\|u_j^m - u_{j-1}^m\|
\le \frac{1}{h_m}\|u_1^m - u_0^m\|
+ \sum_{i=2}^{j}\|p_{i-1}^m - p_{i-2}^m\|.
\tag{3.15}
\label{3.15}
\end{equation}
Setting $j = 1$ in \eqref{3.1}, we obtain
\[
\frac{u_1^m - u_0^m}{h_m} + \mathscr Au_1^m = p_0^m.
\]
Using Lemma \ref{2.1}, we obtain
\[
\frac{1}{h_m}\|u_1^m - u_0^m\|
\le \|p_0^m\| + \|\mathscr Au_0^m\|.
\]
Hence, from \eqref{3.15}, for $j = 2,3,\ldots,m$, we obtain
\begin{equation}
\frac{1}{h_m}\|u_j^m - u_{j-1}^m\|
\le \|P_0\| + \|\mathscr AU_0\|
+ \sum_{i=2}^{j}\|p_{i-1}^m - p_{i-2}^m\|.
\tag{3.16}
\end{equation}
By \eqref{3.2}, we have
\begin{equation}
\frac{p_j^m - p_{j-1}^m}{h_m} + \mathscr B(p_j^m - p_{j-1}^m)
= \frac{p_{j-1}^m - p_{j-2}^m}{h_m}
+ g(t_j^m,F_{j-1}^m) - g(t_{j-1}^m,F_{j-2}^m).
\tag{3.17}
\end{equation}
Then,
\begin{equation*}
    \begin{aligned}
       & \left\langle \frac{p_j^m-p^m_{j-1}}{h_m},\ p^m_j-p^m_{j-1} \right\rangle + \left\langle \mathscr B(p^m_j-p^m_{j-1}),\ p^m_j-p^m_{j-1}\right\rangle \\
        & = \left\langle \frac{p_{j-1}^m-p^m_{j-2}}{h_m},\ p^m_j-p^m_{j-1} \right\rangle + \left\langle g(t^m_j,\ F^m_{j-1})- g(t^m_{j-1},\ F^m_{j-2}),\ p^m_j-p^m_{j-1} \right\rangle.
    \end{aligned}
\end{equation*}
By Lemma \ref{2.1}, it yields
\begin{equation}
\frac{1}{h_m}\|p_j^m - p_{j-1}^m\|
\le \frac{1}{h_m}\|p_{j-1}^m - p_{j-2}^m\|
+ \|g(t_j^m, F_{j-1}^m) - g(t_{j-1}^m, F_{j-2}^m)\|.
\tag{3.18}
\end{equation}
Consequently, for $j = 2,3,\ldots,m$, we have
\[
\frac{1}{h_m}\|p_j^m - p_{j-1}^m\| \le \frac{1}{h_m}\|p_1^m - p_0^m\|
+ \sum_{i=2}^{j}\|g(t_i^m, F_{i-1}^m) - g(t_{i-1}^m, F_{i-2}^m)\|, \nonumber \\
\]
\begin{equation*}
    \begin{aligned}
        \|g(t_i^m, F_{i-1}^m) - g(t_{i-1}^m, F_{i-2}^m)\| & \leq L_g (\ |t_i^m-t^m_{i-1}| )+ \|F^m_{i-1}-F^m_{i-2} \| ) \\
        & \leq L_g (\ |t_i^m-t^m_{i-1}| + k\| u^m_{i-1} - u^m_{i-2}\| \\
        & \quad + k(L_u(|t^m_i-t^m_{i-1}|+ k\|u^m_{i-1} - u^m_{i-2} \|)))\\
        & \leq L_g ((1+kL_u)\ |t_i^m-t^m_{i-1}| + k (1+kL_u) \| u^m_{i-1} - u^m_{i-2}\|).
    \end{aligned}
\end{equation*}
Therefore, 
\begin{equation*}
\begin{aligned}
  \frac{1}{h_m}\|p_j^m-p^m_{j-1} \| & \leq \frac{1}{h_m} \|p^m_1-p^m_0\| + L_g \sum_{i=2}^j ((1+kL_u) |t^m_i-t^m_{i-1}|+k(1+kL_u)\|u^m_{i-1}-u^m_{i-2}\|)\\
  & \leq \frac{1}{h_m} \|p^m_1-p^m_0\| + (1+kL_u)(j-1)h_m + k(1+kL_u) \sum_{i=2}^j \|u^m_{i-1}-u^m_{i-2}\|).
\end{aligned}
\tag{3.19}
\label{3.19}
\end{equation*}
Setting $j = 1$ in \eqref{3.2}, we obtain
\[
\frac{p_1^m - p_0^m}{h_m} + \mathscr Bp_1^m = g(t_1^m, F_0^m).
\]
Using Lemma \ref{2.1}, we obtain
\[
\begin{aligned}
\frac{1}{h_m}\|p_1^m - p_0^m\|
&\le \|g(t_1^m, F_0^m)\| + \|\mathscr Bp_0^m\|\\
& \le L_g \bigg((1+kL_u)|t_1^m| + k(1+kL_u)\|u_0^m\|\bigg) + \|g(0,0)\| + \|\mathscr Bp_0^m\|
\end{aligned}
\]
Hence, from \eqref{3.19}, for $j = 2,3,\ldots,m$, we obtain
\begin{equation*}
\begin{aligned}
\frac{1}{h_m}\|p_j^m - p_{j-1}^m\|
&\le L_g \bigg((1+kL_u)|t_1^m| + k(1+kL_u)\|u_0^m\|\bigg) + \|g(0,0)\| + \|\mathscr Bp_0^m\| \nonumber \\
&\quad + (j-1) (1+kL_u) h_m
+ k(1+kL_u) \sum_{i=2}^{j}\|u_{i-1}^m - u_{i-2}^m\| \\
& \le (1+kL_u)2T+ k(1+kL_u) \|U_0\| + \|g(0,0)\|+\|\mathscr B P_0\|
\\
&\quad + (j-1) (1+kL_u) h_m + k(1+kL_u) \sum_{i=2}^j \|u^m_{i-1}-u^m_{i-2}\|\\
&\le \alpha_3+\beta_2 \sum_{i=2}^j \|u^m_{i-1}-u^m_{i-2}\|,
\end{aligned}
\tag{3.20}
\end{equation*}
where $\alpha_3= (1+kL_u)2T+ k(1+kL_u) \|U_0\| + \|g(0,0)\|+\|\mathscr BP_0\| \ \text{and}\ \beta_2=  k(1+kL_u)$.
\\\\
Similarly,
\begin{equation*}
\begin{aligned}
    \frac{1}{h_m}\|u_j^m - u_{j-1}^m\|
& \le \|P_0\| + \|\mathscr AU_0\|
+ \sum_{i=2}^{j}\|p_{i-1}^m - p_{i-2}^m\|\\
& \le \alpha_4 + \sum_{i=2}^{j}\|p_{i-1}^m - p_{i-2}^m\|,
\end{aligned}
\end{equation*}
where $\alpha_4= \|P_0\| + \|\mathscr AU_0\|$.
\\\\
By applying Gronwall's inequality, it follows that
\[
\frac{1}{h_m}\bigg(\|u_j^m - u_{j-1}^m\| + \|p_j^m - p_{j-1}^m\|\bigg)
\]
remains bounded for all $j = 1,2,\ldots,m$ and every $m \in \mathbb{N}$. This completes the proof.
\end{proof}

\section{Convergence Analysis and Error Estimates}\label{4}
We define $X^m(t)$, $P^m(t)$, $U^m(t)$, and $V^m(t)$ as follows
\begin{equation}
X^m(t)=
\begin{cases}
u_0^m, & t=t_0^m,\\[2mm]
u_{j-1}^m+\dfrac{1}{h_m}(t-t_{j-1}^m)(u_j^m-u_{j-1}^m),
& t\in (t_{j-1}^m,t_j^m],
\end{cases}
\tag{4.1}
\end{equation}

\begin{equation}
P^m(t)=
\begin{cases}
p_0^m, & t=t_0^m,\\[2mm]
p_{j-1}^m+\dfrac{1}{h_m}(t-t_{j-1}^m)(p_j^m-p_{j-1}^m),
& t\in (t_{j-1}^m,t_j^m],
\end{cases}
\tag{4.2}
\end{equation}
\begin{equation}
\mathscr U^m(t)=
\begin{cases}
u_0^m, & t=t_0^m,\\
u_j^m, & t\in (t_{j-1}^m,t_j^m],
\end{cases}
\tag{4.3}
\end{equation}
and
\begin{equation}
\mathscr V^m(t)=
\begin{cases}
p_0^m, & t=t_0^m,\\
p_j^m, & t\in (t_{j-1}^m,t_j^m].
\end{cases}
\tag{4.4}
\end{equation}
For $t\in (t_{j-1}^m,t_j^m]$, $1\le j\le m$, define
\begin{equation}
\mathscr Q^m(t)=g(t_j^m,F_{j-1}^m), \tag{4.5}
\end{equation}
and
\begin{equation}
\mathscr G^m(t)=p_{j-1}^m. \tag{4.6}
\end{equation}
Then equations \eqref{3.1}--\eqref{3.2} can be expressed as
\begin{equation}
\frac{d^-X^m}{dt}(t)+\mathscr A\mathscr U^m(t)=\mathscr G^m(t), \quad t\in (0,T], \tag{4.7}
\label{4.7}
\end{equation}
\begin{equation}
\frac{d^-P^m}{dt}(t)+\mathscr B\mathscr V^m(t)=\mathscr Q^m(t), \quad t\in (0,T], \tag{4.8}
\end{equation}
where $\frac{d^-}{dt}$ represents the left derivative in $(0, T]$. For $t\in (0, T]$, we obtain
\begin{equation}
X^m(t)+\int_0^t \mathscr A\mathscr U^m(s)\,ds
=U_0+\int_0^t \mathscr G^m(s)\,ds, \tag{4.9}
\label{4.9}
\end{equation}
\begin{equation}
P^m(t)+\int_0^t \mathscr B\mathscr V^m(s)\,ds
=P_0+\int_0^t \mathscr Q^m(s)\,ds. \tag{4.10}
\label{4.10}
\end{equation}
Let $C([0, T]; B)$ denote the space of all continuous functions from $[0, T]$ into $B$.

\begin{lemma}\label{lemma 4.1}
There exist functions $u, p \in C([0,T]; B)$ such that
\[
X^{m}(t) \to u(t) \quad \text{and} \quad P^{m}(t) \to p(t)
\]
uniformly on $[0, T]$. In addition, the functions $u(t)$ and $p(t)$ are differentiable almost everywhere on $[0, T]$.
\end{lemma}

\begin{proof}
Let $t \in (t^{m}_{i-1},t^{m}_{i}]$ and $t \in (t^{k}_{j-1},t^{k}_{j}]$ with
$t^{m}_{i} \le t^{k}_{j}$, where $1 \le i \le m$ and $1 \le j \le k$.
From \eqref{4.7}, we obtain
\begin{align}
\Big\langle \frac{d^{-}X^{m}}{dt}(t)-\frac{d^{-}X^{k}}{dt}(t),
\mathscr U^{m}(t)- \mathscr U^{k}(t) \Big\rangle
+ \langle \mathscr A(\mathscr U^{m}(t)-\mathscr U^{k}(t)), \mathscr U^{m}(t)-\mathscr U^{k}(t)\rangle
\nonumber \\
= \langle \mathscr G^{m}(t) - \mathscr G^{k}(t), \mathscr U^{m}(t)- \mathscr U^{k}(t)\rangle .
\tag{4.11}
\label{4.11}
\end{align}
Since
\begin{align*}
\Big\langle \frac{d^{-}X^{m}}{dt}(t)-\frac{d^{-}X^{k}}{dt}(t),
\mathscr U^{m}(t) - \mathscr U^{k}(t) \Big\rangle
&=
\Big\langle \frac{d^{-}X^{m}}{dt}(t)-\frac{d^{-}X^{k}}{dt}(t),
X^{m}(t)-X^{k}(t) \Big\rangle \\
&\quad -
\Big\langle \frac{d^{-}X^{m}}{dt}(t)-\frac{d^{-}X^{k}}{dt}(t),
X^{m}(t)-X^{k}(t) \\
& \quad -\mathscr U^{m}(t)+ \mathscr U^{k}(t) \Big\rangle. 
\end{align*}
Using \eqref{4.11} together with Lemma \ref{2.1}, we obtain
\begin{equation}
\frac{1}{2}\frac{d}{dt}\|X^{m}(t)-X^{k}(t)\|^{2}
\le 4C^{2}(h_{m}+h_{k})
+ \|\mathscr G^{m}(t)- \mathscr G^{k}(t)\|\,
\|\mathscr U^{m}(t) - \mathscr U^{k}(t)\|.
\tag{4.12}
\label{4.12}
\end{equation}
Similarly, we obtain
\begin{equation}
\frac{1}{2}\frac{d}{dt}\|P^{m}(t)-P^{k}(t)\|^{2}
\le 4C^{2}(h_{m}+h_{k})
+ \|\mathscr Q^{m}(t) - \mathscr Q^{k}(t)\|\,
\|\mathscr V^{m}(t)-\mathscr V^{k}(t)\|.
\tag{4.13}
\label{4.13}
\end{equation}
We now consider
\begin{align}
\|\mathscr U^{m}(t)-\mathscr U^{k}(t)\|
&\le \|\mathscr U^{m}(t)-X^{m}(t)\| + \|X^{m}(t)-X^{k}(t)\|
+ \|\mathscr U^{k}(t)-X^{k}(t)\| \nonumber \\
&\le 2C(h_{m}+h_{k}) + \|X^{m}(t)-X^{k}(t)\|,
\tag{4.14}
\end{align}
Similarly, we obtain
\begin{equation}
\|\mathscr V^{m}(t)-\mathscr V^{k}(t)\|
\le 2C(h_{m}+h_{k}) + \|P^{m}(t)-P^{k}(t)\|.
\tag{4.15}
\end{equation}
For $t\in (t^m_{i-1}, t^m_i]$ and $t \in (t^k_{j-1}, t^k_j), \ 1\le i\le m, \ 1\le j\le k,$ consider
\[
\begin{aligned}
   \|\mathscr G^m(t)-\mathscr G^k(t)\|&=\|p^m_{i-1}-p^k_{j-1}\| \\
   & \le \|p^m_{i-1}-\mathscr V^m(t)\|+\|\mathscr V^m(t)-\mathscr V^k(t)\|+\|\mathscr V^k(t)-p^k_{j-1}\|\\
   & \le C(h_m+h_k)+\|\mathscr V^m(t)-\mathscr V^k(t)\| \\
   & \le 3C(h_m+h_k) + \|P^m(t)-P^k(t)\|
\end{aligned}
\]
and 
\[
\begin{aligned}
    \|\mathscr Q^m(t)-\mathscr Q^k(t)\| &= \|g(t^m_i, F^m_{i-1})-g(t^k_j, F^k_{j-1})\| \\
    & \le L_g ((1+kL_u) |t^m_i-t^k_j| + k(1+kL_u){\|u^m_{i-1}-u_{j-1}^k} \|\\
    & \le L_g ((1+kL_u) |t^m_i-t^k_j| + k(1+kL_u)\{\|u^m_{i-1}- \mathscr U^m(t) \|\\
    &\quad + \|\mathscr U^m(t)-\mathscr U^k(t)\| + \|\mathscr U^k(t)- u_{j-1}^k\|\} \\
    & \le \{(1+kL_u)+ k(1+kL_u)C\} (h_m+h_k)+ k(1+kL_u) \|\mathscr U^m(t)-\mathscr U^k(t)\| \\
    & \le \{(1+kL_u)+ k(1+kL_u)C\} (h_m+h_k)+ k(1+kL_u)\{2C(h_m+h_k) \\
    & \quad +\|X^m(t)-X^k(t)\|\}\\
    & \le \{(1+kL_u)+ Ck(1+kL_u) + 2Ck(1+kL_u)\} (h_m+h_k)\\ 
    &\quad + k(1+kL_u)\|X^m(t)-X^k(t)\|\\
    & \le (1+kL_u)(1+3Ck)(h_m+h_k) + k(1+L_u k) \|X^m(t)-X^k(t)\| \\
    & \le A (h_m+h_k) + B \|X^m(t)-X^k(t)\|
\end{aligned}
\]
where, $A= (1+kL_u)(1+3Ck),\ B=k(1+L_u k)$.

Here,
\[ 
\begin{aligned}
    \|\mathscr Q^m(t)-\mathscr Q^k(t)\| \|\mathscr V^m(t)-\mathscr V^k(t)\| & \le \{ A (h_m+h_k) + B \|X^m(t)-X^k(t)\| \} \{ 2C(h_m+h_k) \\
    & \quad + \|P^m(t)-P^k(t)\|\} \\
    & = 2AC(h_m+h_k)^2 +A(h_m+h_k) \|P^m(t)-P^k(t)\| \\ 
    &\quad + 2BC (h_m+h_k) \|X^m(t)-X^k(t)\|+B\|X^m(t)-X^k(t)\| \\
    &\quad  \|P^m(t)-P^k(t)\|.
\end{aligned}
\]
Hence, from \eqref{4.12} and \eqref{4.13}, we obtain
\[
\begin{aligned}
   & \frac{1}{2}\frac{d}{dt}(\|X^m(t)-X^k(t)\|^2+\|P^m(t)-P^k(t)\|^2) \\
   & \le 8C^2(h_m+h_k)+ \alpha (h_m+h_k) + \beta (h_m+h_k)^2 \\
   &\quad + \gamma (h_m+h_k) \|X^m(t)-X^k(t)\|+ \delta (h_m+h_k) \|P^m(t)-P^k(t)\|\\ 
   & \quad + (1+B)\|X^m(t)-X^k(t)\|\|P^m(t)-P^k(t)\|,\\
   & \le (h_m+h_k)[8C^2 + \alpha + 2 \gamma C + 2 \delta C+ \beta (h_m+h_k)] + (1+B)\|X^m(t)-X^k(t)\| \|P^m(t)-P^k(t)\|
\end{aligned}
\]
where $\alpha,\ \beta,\ \gamma,\ \delta>0$ are constant depending only on $C,\ k,\ L_u$.
\\\\
For $B\ge 0, \ \exists \ M>0$, s.t. 
\[
(1+B)\|X^m(t)-X^k(t)\| \|P^m(t)-P^k(t)\| \le M (\|X^m(t)-X^k(t)\|^2+\|P^m(t)-P^k(t)\|^2)
\]
Hence,
\[
\frac{d}{dt}
\big(
\|X^{m}(t)-X^{k}(t)\|^{2}
+ \|P^{m}(t)-P^{k}(t)\|^{2}
\big)
\le \psi_{mk}
+ 2M\big(
\|X^{m}(t)-X^{k}(t)\|^{2}
+ \|P^{m}(t)-P^{k}(t)\|^{2}
\big),
\]
where
\[
\psi_{mk}
= 2(h_{m}+h_{k})\big[8C^2+\alpha +2\gamma C +2\delta C+\beta (h_{m}+h_{k}) \big].
\]
Since $X^{m}(0)=U_{0}$ and $P^{m}(0)=P_{0}$ for all $m\in\mathbb{N}$, it follows that for $t \in [0,T]$, we have
\begin{equation*}
\begin{aligned}
    &\|X^{m}(t)-X^{k}(t)\|^{2}
+ \|P^{m}(t)-P^{k}(t)\|^{2}\\
& \le T \psi_{mk} + 2M\int_0^t\big(
\|X^{m}(s)-X^{k}(s)\|^{2}
+ \|P^{m}(s)-P^{k}(s)\|^{2}
\big)ds
\quad t\in[0, T].
\end{aligned}
\end{equation*}
Using Gronwall's inequality, we have
\begin{equation*}
    \|X^{m}(t)-X^{k}(t)\|^{2}
+ \|P^{m}(t)-P^{k}(t)\|^{2}
 \le T \psi_{mk} e^{2MT} \le T \psi_{mk} e^{2MT}, \ \
\forall t\in[0, T].
\tag{4.16}
\label{4.16}
\end{equation*}
Thus, $\{X^{m}(t)\}$ and $\{P^{m}(t)\}$ are Cauchy sequences in
$C([0,T]; B)$. Hence, there exist
$u, p \in C([0,\ T]; B)$ such that
$X^{m}(t)\to u(t)$ and $P^{m}(t)\to p(t)$ uniformly on $[0,\ T]$.
Furthermore, the uniform Lipschitz continuity of $\{X^{m}(t)\}$ and $\{P^{m}(t)\}$
implies that $u(t)$ and $p(t)$ are Lipschitz continuous function on $[0,\ T]$. Thus, $\frac{du}{dt},\ \frac{dp}{dt} \in L^{\infty}\bigg( [0,T];\ B\bigg).$ Hence proved.
\end{proof}
We now present several results concerning the limit functions $u$ and $p$.
\begin{lemma}
The errors $\|X^m(t)-u(t)\|,\ \|P^m(t)-p(t)\|,\ \|p^m_i-p(t^m_i)\|$ and $\|p^m_i-p(t^m_i)\|$ admit the following estimates:
\[
\|X^m(t)-u(t)\|+\|P^m(t)-p(t)\|\le \frac{\mathscr C_1}{\sqrt{m}},\ 
\forall t\in[0, T], \text{for all}\  m\in \mathbb{N}\  \text{and for some constant} \ \mathscr C_1>0.
\]
and
\[
\|u_i^m-u(t_i^m)\|+\|p_i^m-p(t_i^m)\|
\le \frac{\mathscr C_2}{\sqrt{m}}, \quad i=1,2,\dots,m,
\]
and $m\in \mathbb{N}$ for some constants $\mathscr C_2>0$. Moreover, $\|u^m_i-u(t)\|+\|p^m_i-p(t^m_i)\| \le \frac{\mathscr C_2}{\sqrt{m}}$ for all $t\in (t^m_{i-1},\ t^m_{i}).$
\end{lemma}

\begin{proof}
By letting $k \to \infty$ in inequality \eqref{4.16}, we have
\[
\|X^{m}(t)-u(t)\| + \|P^{m}(t)-p(t)\| \le \frac{\mathscr C_{1}}{\sqrt{m}},
\quad \forall\, t \in [0,\ T],\; \forall  m \in \mathbb{N},
\]
for some constant $\mathscr C_{1}>0$. Now, for $t \in (t^{m}_{i-1}, t^{m}_{i}]$, $1 \le i \le m$, we have
\begin{align*}
\|u^{m}_{i-1}- u(t)\| + \|p^{m}_{i-1}-p(t)\|
&\le \|u^{m}_{i-1}-X^{m}(t)\| + \|X^{m}(t)-u(t)\|  \\
&\quad + \|p^{m}_{i-1}-P^{m}(t)\| + \|P^{m}(t)-p(t)\| \\
&\le 2Ch_{m} + \|X^{m}(t)- u(t)\| + \|P^{m}(t)-p(t)\| \\
&\le \frac{2T C}{m} + \frac{\mathscr C_{1}}{\sqrt{m}}
\le \frac{2T C + \mathscr C_{1}}{\sqrt{m}}.
\end{align*}
Hence, from Lemma \ref{lemma 3.2}, we obtain
\begin{align*}
\|u^{m}_{i}-u(t)\| + \|p^{m}_{i}-p(t)\|
&\le \|u^{m}_{i}-u^{m}_{i-1}\| + \|u^{m}_{i-1}-u(t)\| \\
&\quad + \|p^{m}_{i}-p^{m}_{i-1}\| + \|p^{m}_{i-1}-p(t)\| \\
&\le Ch_{m} + \|u^{m}_{i-1}-u(t)\| + \|p^{m}_{i-1}-p(t)\| \\
&\le \frac{3T C + \mathscr C_{1}}{\sqrt{m}} .
\end{align*}
Hence, for all $t \in (t^{m}_{i-1}, t^{m}_{i}]$, $i=1,2,\dots,m$, and $m \in \mathbb{N}$,
\[
\|u^{m}_{i}-u(t)\| + \|p^{m}_{i}-p(t)\|
\le \frac{\mathscr C_{2}}{\sqrt{m}},
\]
where $\mathscr C_{2}=3TC + \mathscr C_{1}$. In particular,
\[
\|u^{m}_{i}-u(t^{m}_{i})\| + \|p^{m}_{i}-p(t^{m}_{i})\|
\le \frac{\mathscr C_{2}}{\sqrt{m}} .
\]
This completes the proof.
\end{proof}

\section{Main Results:}\label{5}
\begin{theorem}
\label{thm:main}
Under the assumptions \textnormal{(H1)--(H3)}, the problem \eqref{2.5}--\eqref{2.7} has a unique strong solution on $[0,T]$.
\end{theorem}

\begin{proof}
Let the pair of functions $u(t)$ and $p(t)$ which are obtained in Lemma \ref{lemma 4.1}. 
Since
\[
\|\mathscr U^{m}(t)-u(t)\|
\le \|\mathscr U^{m}(t)-X^{m}(t)\| + \|X^{m}(t)-u(t)\|
\le 2Ch_{m} + \|X^{m}(t)-u(t)\|,
\]
and
\[
\|\mathscr V^{m}(t)-p(t)\|
\le 2Ch_{m} + \|P^{m}(t)-p(t)\|.
\]
Hence, $\mathscr U^{m}(t) \to u(t)$ and $\mathscr V^{m}(t) \to p(t)$ uniformly on $[0, T]$.
Consequently, $\|\mathscr U^{m}(t)\|$ and $\|\mathscr V^{m}(t)\|$ are uniformly bounded on $[0, T]$.

Next, for $t \in (t^{m}_{i-1},t^{m}_{i}], i=1,2,\dots,m, \ m\in \mathbb{N}$, we estimate 
\[
\begin{aligned}
    \|\mathscr G^{m}(t)- p(t)\|
&\le \|p^m_{i-1}-p(t)\|\\
& \le \|p^m_{i-1}-P^m(t)\| + \|P^m(t)-p(t)\|\\
& \le Ch_{m} + \|P^{m}(t)-p(t)\|,
\end{aligned}
\]
and 
\begin{align*}
&\|\mathscr Q^{m}(t)-g(t,f(t)u(t),f(h(t,f(t)u(t)))u(h(t,f(t)u(t))))\|\\
&\le L_g\bigl(|t^{m}_{i}-t| + k\|u^{m}_{i-1}-u(t)\|+k(L_u(|t^m_i-t|+k\|u^m_{i-1}-u(t)\|))\bigr) \\
&\le L_g\bigl((1+kL_u)|t^{m}_{i}-t|+k(1+kL_u)\|u^m_{i-1}-u(t)\| \bigr) \\
&\le L_g\bigl((1+kL_u)h_m+k(1+kL_u)(\|u^m_{i-1}-X^m(t)\|+\|X^m(t)-u(t)\|)\bigr)\\
& \le L_g \bigl((1+kL_u)(1+kC)h_m+ \|X^m(t)-u(t)\|\bigr)
\end{align*}
Thus, $\mathscr Q^{m}(t) \to g(t,F(t))$  and $\mathscr G^{m}(t) \to p(t)$ uniformly on $[0,T]$. Thus, $\|\mathscr Q^m(t)\|$ and $\|\mathscr G^m(t)\|$ are bounded uniformly on $[0,T]$. 
By Lemma \ref{lemma 3.2}, $\|\tfrac{dX^{m}}{dt}\|$ and
$\|\tfrac{dP^{m}}{dt}\|$ are uniformly bounded on $[0,T]$. Therefore, $\|\mathscr A\mathscr U^{m}(t)\|$ and $\|\mathscr B\mathscr V^{m}(t)\|$ are uniformly bounded on $[0, T]$.

Using \eqref{4.9} and \eqref{4.10}, for every $b \in B$, we obtain
\[
\int_{0}^{t}\langle \mathscr A\mathscr U^{m}(s), b\rangle\,ds
= \langle U_{0},b\rangle - \langle X^{m}(t), b\rangle
+ \int_{0}^{t}\langle \mathscr G^{m}(s), b\rangle\,ds,
\]
\[
\int_{0}^{t}\langle \mathscr B\mathscr V^{m}(s), b\rangle\,ds
= \langle P_{0},b\rangle - \langle P^{m}(t),b\rangle
+ \int_{0}^{t}\langle \mathscr Q^{m}(s), b\rangle\,ds.
\]
Using Lemma \ref{lem2.2} together with
the bounded convergence theorem, we have
\begin{equation}
\int_{0}^{t}\langle \mathscr Au(s),b\rangle\,ds
= \langle U_{0},b\rangle - \langle u(t),b\rangle
+ \int_{0}^{t}\langle p(s),b\rangle\,ds,
\label{5.1}
\end{equation}
\begin{equation}
\int_{0}^{t}\langle \mathscr Bp(s), b\rangle\,ds
= \langle P_{0},b\rangle - \langle p(t),b\rangle
+ \int_{0}^{t}\langle g(s,f(s)u(s),f(h(s,f(s)u(s)))u(h(s,f(s)u(s))), b\rangle\,ds.
\label{5.2}
\end{equation}
As $\mathscr{A}u(t)$ and $\mathscr{B}p(t)$ are Bochner integrable on $[0,T]$, it follows from
\eqref{5.1}-\eqref{5.2} that
\[
\begin{aligned}
    \frac{du}{dt} + \mathscr Au(t) &= p(t), \quad \text{a.e. } t \in [0, T], \\
    u(0)&=U_{0}
\end{aligned}
\]
and 
\[
\begin{aligned}
    \frac{dp}{dt} + \mathscr Bp(t) &= g(t,f(t)u(t),f(h(t,f(t)u(t)))u(h(t,f(t)u(t)))\\
    p(0)&=P_{0}.
\end{aligned}
\]
Hence, the functions $u(t)$ and $p(t)$ constitute a strong solution to \eqref{2.5}--\eqref{2.7} on $[0,T]$.
\\\\
To prove uniqueness, let $(u_{1},p_{1})$ and $(u_{2},p_{2})$ are two strong solutions of \eqref{2.5}--\eqref{2.7}.
Set $u=u_{1}-u_{2}$ and $p=p_{1}-p_{2}$.
Then
\[
\begin{aligned}
    \frac{du}{dt} + \mathscr Au(t) &= p(t), \\
\frac{dp}{dt} + \mathscr Bp(t) &= g(t,f(t)u_1(t),f(h(t,f(t)u_1(t)))u_1(h(t,f(t)u_1(t)))) \\
& \quad - g(t,f(t)u_2(t),f(h(t,f(t)u_2(t)))u_2(h(t,f(t)u_2(t)))),\\
u(0)=p(0)&=0.
\end{aligned}
\]
Using Lemma \ref{lem2.1}, we obtain
\[
\frac{d}{dt}\|u(t)\|^{2} \le 2\|u(t)\|\,\|p(t)\|,
\]
\[
\frac{d}{dt}\|p(t)\|^{2}
\le 2L_g (k(1+kL_u))\|u(t)\|\,\|p(t)\|
\le 2C\|u(t)\|\,\|p(t)\|.
\]
Hence,
\[
\frac{d}{dt}\bigl(\|u(t)\|^{2}+\|p(t)\|^{2}\bigr)
\le (C+1)\bigl(\|u(t)\|^{2}+\|p(t)\|^{2}\bigr),\ t\in [0,T].
\]
Thus,
\[
(\|u(t)\|^{2}+\|p(t)\|^{2})
\le (C+1)\int_0^1\bigl(\|u(s)\|^{2}+\|p(s)\|^{2}\bigr)ds,\ t\in [0,T].
\]
By applying Gronwall’s inequality, we obtain
\[
\|u(t)\|^{2}+\|p(t)\|^{2}=0 \quad \forall\, t \in [0, T],
\]
which implies $u_{1}(t)=u_{2}(t)$ and $p_{1}(t)=p_{2}(t),\  \forall\, t \in [0, T]$.
Hence, the solution is unique.
\end{proof}
\begin{theorem}
Let $(u,p)$ and $(v,w)$ denote two strong solution pairs of \eqref{2.5}-\eqref{2.7} corresponding to $(U_0,P_0,g)$ and $(V_0,W_0,g^{*})$, respectively. Assume that $(U_0,P_0,g)$ and $(V_0,W_0,g^{*})$ fulfills the assumptions
(H2)-(H3), then the following inequality holds
\begin{equation*}
\begin{aligned}
    & \|u(t)-v(t)\|^{2}+\|p(t)-w(t)\|^{2}\\ 
& \le
(\|U_0-V_0\|^{2}+\|P_0-W_0\|^{2}
+\int_0^T \|g(s, f(s)u(s), f(h(t,f(s)u(s)))u(h(t,f(s)u(s)))) \\
& \quad -g^{*}(s, f(s)u(s), f(h(t,f(s)u(s)))u(h(t,f(s)u(s))))\|^{2}ds )e^{2t},\ \forall t\in[0, T].
\end{aligned}
\end{equation*}
\end{theorem}

\begin{proof}
Let $m(t)=u(t)-v(t)$ and $n(t)=p(t)-w(t)$. Then,
\[
\frac{dm}{dt}+\mathscr Am(t)=n(t),
\]
\[
\begin{aligned}
    \frac{dn}{dt}+\mathscr Bn(t)&=g(t,f(t)u(t),f(h(t,f(t)u(t))) u(h(t,f(t)u(t))))\\
    &\quad -g^{*}(t,f(t)v(t),f(h(t,f(t)v(t)))v(h(t,f(t)v(t)))),
\end{aligned}
\]
\[
m(0)=U_0-V_0,\qquad n(0)=P_0-W_0.
\]
By Lemma \ref{lem2.1}, for $t\in(0, T]$, we get
\[
\frac{d}{dt}(\|m(t)\|^{2}) \le 2\|n(t)\|\|m(t)\|,
\]
and 
\[
\begin{aligned}
    \frac{d}{dt}(\|n(t)\|^{2}) & \le
2\|g(t,f(t)u(t),f(h(t,f(t)u(t)))u(h(t,f(t)u(t)))) \\
    &\quad -g^{*}(t,f(t)v(t),f(h(t,f(t)v(t)))v(h(t,f(t)v(t)))\|\|n(t)\|.
\end{aligned}
\]
Therefore,
\[
\begin{aligned}
    \frac{d}{dt}\big(\|m(t)\|^{2}+\|n(t)\|^{2}\big)
& \le
\|m(t)\|^2+ 2\|n(t)\|^2
+\|g(t,f(t)u(t),f(h(t,f(t)u(t)))u(h(t,f(t)u(t)))) \\
& \quad -g^{*}(t,f(t)v(t),f(h(t,f(t)v(t)))v(h(t,f(t)v(t))))\|^2.
\end{aligned}
\]
Thus, for $t\in [0,T]$, we get
\[
\begin{aligned}
    \|m(t)\|^{2}+\|n(t)\|^{2}
& \le
\|m(0)\|^{2}+\|n(0)\|^{2}
+\int_{0}^{t}\|g(s,f(s)u(s),f(h(s,f(s)u(s)))u(h(s,f(s)u(s)))) \\ 
& \quad -g^{*}(s,f(s)v(s),f(h(s,f(s)v(s)))v(h(s,f(s)v(s))))\|^{2}ds \\
& \quad +2\int_{0}^{t}(\|m(s)\|^{2}+\|n(s)\|^{2})ds.
\end{aligned}
\]
Applying Gronwall’s inequality, we obtain
\[
\begin{aligned}
    \|m(t)\|^{2}+\|n(t)\|^{2}
& \le \bigg(
\|m(0)\|^{2}+\|n(0)\|^{2}
+\int_{0}^{T}\|g(s,f(s)u(s),f(h(s,f(s)u(s)))u(h(s,f(s)u(s)))) \\ 
& \quad -g^{*}(s,f(s)v(s),f(h(s,f(s)v(s)))v(h(s,f(s)v(s))))\|^{2}ds\bigg)e^{2t}.
\end{aligned}
\]
Hence, the result follows.
\end{proof}
\section{Application}\label{6}
\begin{figure}[H]
\centering
\includegraphics[width=0.7\textwidth]{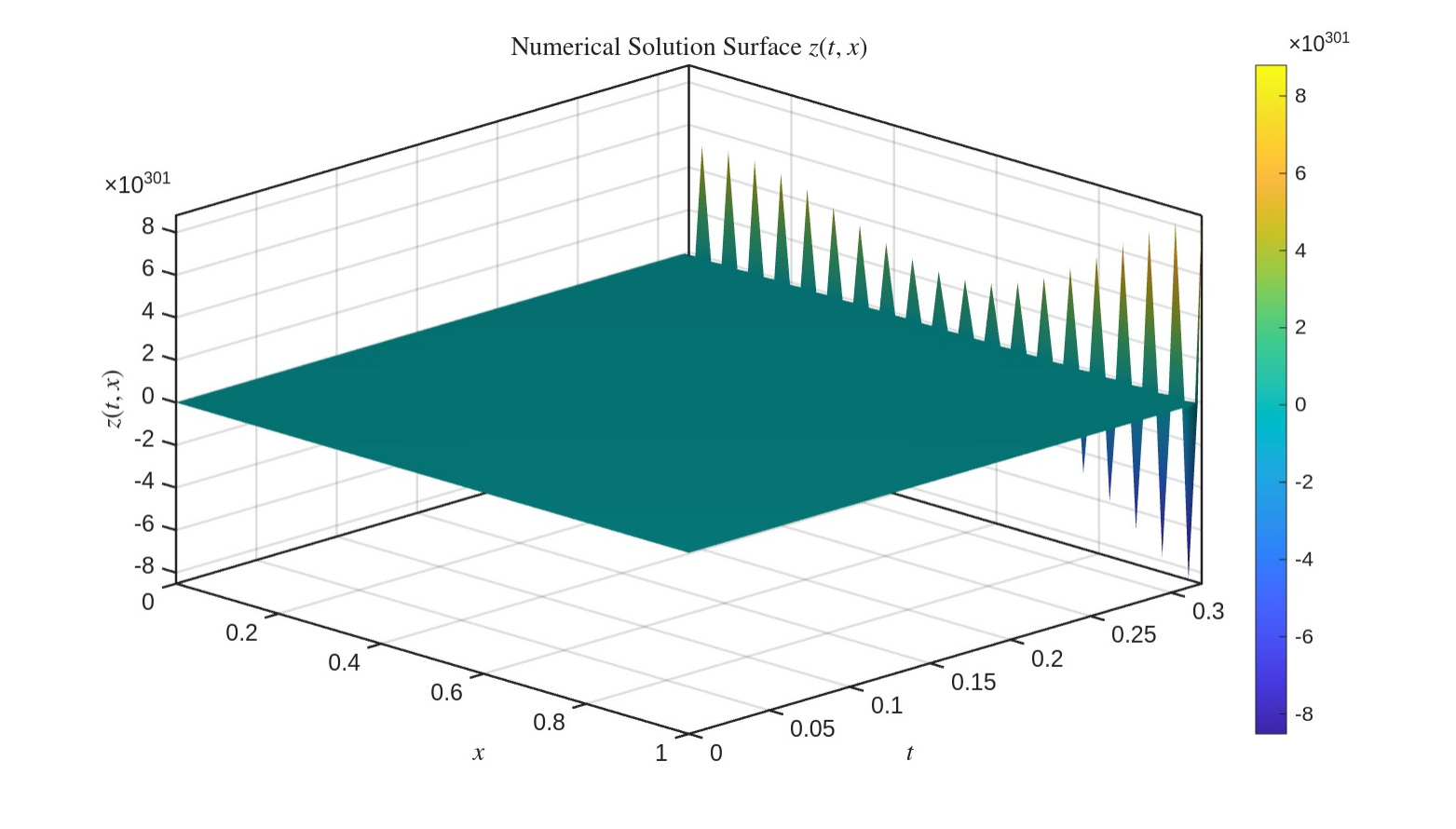}
\caption{Numerical solution surface $z(t,x)$ for the proposed example.}
\label{fig:solution}
\end{figure}

We consider the following example to illustrate the applicability of the obtained results.
\[
\frac{\partial^2}{\partial t^2}\bigg(\frac{z(t,x)}{f(t,x)}\bigg)
+\frac{\partial^4}{\partial x^4}\bigg(\frac{z(t,x)}{f(t,x)}\bigg)
= 2\frac{\partial^3}{\partial t\partial x^2}\bigg(\frac{z(t,x)}{f(t,x)}\bigg)
+g(t,z(t,x),z(h(t,z(t,x)))) \tag{6.1}
\label{6.1}
\]
for $t\in(0,T]$, $x\in(0,1)$. The unknown function $z$ maps from $[0,T]$ into $B$, where $B=H^4(0,1)$, which is a Banach algebra under pointwise multiplication.
\\\\
The initial conditions are
\[
z(0,x)=x(1-x), \qquad
\frac{\partial z}{\partial t}(0,x)=\sin(\pi x),
\]
\[
\frac{\partial^2 z}{\partial x^2}(0,x)=\cos(\pi x), \ \forall x\in (0,1),
\]
and the boundary conditions are
\[
z(t,0)=z(t,1), \qquad \frac{\partial z}{\partial t}(t,0)=\frac{\partial z}{\partial t}(t,1) 
\]
and
\[
\frac{\partial^2 z}{\partial x^2}(t,0)=
\frac{\partial^2 z}{\partial x^2}(t,1).
\]
Let
\[
f(t,x)=1+t+x, \quad (t,x)\in[0,T]\times(0,1)
\]
and define
\[
h:(0,T]\times B\to(0,T].
\]
Define the nonlinear function
\[
g:(0,T]\times B\times B\to B
\]
by
\[
g(t,y_1,y_2)(x)=\lambda(t+y_1(x)+y_2(x)), \quad x\in(0,1),
\]
where $\lambda>0$ is a constant.
\\\\
Clearly, the initial data belong to $H^4(0,1)$. Moreover, the function $f(t,x)=1+t+x$ is bounded on $[0,T]\times(0,1)$, since
\[
|f(t,x)| \leq T+2.
\]
Hence, $\|f\|\leq k$, where $k=T+2$. In addition, since $t\geq 0$ and $x>0$, we have
\[
f(t,x)\geq 1,
\]
and therefore
\[
\inf_{(t,x)\in[0,T]\times(0,1)} |f(t,x)| \geq 1.
\]
Thus, the condition holds with $\mathscr{K}=1$.
\\\\
\medskip
\noindent
Next, we verify the Lipschitz condition for $g$. Let $t,s \in [0,T]$ and $y_1,y_2,z_1,z_2 \in B $. 
\\
Recall that
\[
g(t,y_1,y_2)(x) = \lambda\big(t + y_1(x) + y_2(x)\big), \quad x \in (0,1).
\]
Then
\[
g(t,y_1,y_2) - g(s,z_1,z_2)
= \lambda\big[(t-s) + (y_1-z_1) + (y_2-z_2)\big].
\]
Taking the $H^4$-norm, we obtain
\[
\|g(t,y_1,y_2)-g(s,z_1,z_2)\|_{H^4}
= \lambda \left\|(t-s) + (y_1-z_1) + (y_2-z_2)\right\|_{H^4}.
\]
Using the triangle inequality in $H^4(0,1)$, it follows that
\[
\|g(t,y_1,y_2)-g(s,z_1,z_2)\|_{H^4}
\le \lambda \left( \|t-s\|_{H^4} + \|y_1-z_1\|_{H^4} + \|y_2-z_2\|_{H^4} \right).
\]
Therefore,
\[
\|g(t,y_1,y_2)-g(s,z_1,z_2)\|_{H^4}
\le L_g \left( |t-s| + \|y_1-z_1\|_{H^4} + \|y_2-z_2\|_{H^4} \right),
\]
where $L_g = \lambda$. Hence, $g$ satisfies the Lipschitz condition on $[0,T]\times B \times B$.
\\\\
Thus, if $\lambda \leq 1$, then, by Theorem~\ref{thm:main}, Example~\ref{6.1} admits a unique strong solution.
\\\\
To illustrate the behavior of the solution, a numerical simulation is carried out using a finite difference scheme. The resulting solution surface $z(t,x)$ over the domain is presented in Figure~\ref{fig:solution}.

From Figure~\ref{fig:solution}, it can be observed that the solution remains smooth and bounded over the domain, indicating stable behavior consistent with the theoretical results.

\section{Conclusion}
\noindent
In conclusion, this work studied a hybrid Euler--Bernoulli beam-type equation with deviated argument in a Banach algebra. By applying Rothe’s method along with semigroup theory and Gronwall-type inequalities, we established the existence and uniqueness of a strong solution under suitable conditions. An example was also presented to demonstrate the applicability of the results, and a numerical solution surface is displayed to demonstrate the behavior of the solution.

As a future scope, this work can be extended to fractional order hybrid Euler--Bernoulli beam equations with deviated argument to capture memory effects and more complex dynamical behavior.

\section{Statements and Declarations}
\textbf{Funding}: N/A. \\
\textbf{Data availability}: N/A.\\
\textbf{Conflict of interest} The author declares no competing interests. \\
\textbf{Compliance with Ethical Standards}
This article does not contain any studies with human participants or animals performed by the authors.
\\
\textbf{Authors Contribution}
The authors contributed equally to this work. All authors read and approved the final manuscript.
  
\end{document}